# Dislocated generalized Branciari b-metric spaces and fixed point theorems

**Jawad Ettayb**

Independent researcher, Had Soualem, Morocco
E-mail: jawad.ettayb@gmail.com

**Summary.** In this paper, we introduce dislocated generalized Branciari b-metric spaces and prove the Banach and Kannan fixed point theorems in complete dislocated generalized Branciari b-metric spaces. On the other hand, we introduce dislocated quasi-generalized Branciari b-metric spaces and quasi-generalized Branciari b-metric spaces and obtain the Banach and Kannan fixed point theorems in complete dislocated quasi-generalized Branciari b-metric spaces and complete quasi-generalized Branciari b-metric spaces.

## 1 INTRODUCTION

Fixed point theory is one of the fundamental branches of nonlinear functional analysis and has attracted considerable attention due to its significant applications in various areas of mathematics and applied sciences. Among the classical results in this field, the Banach contraction principle plays a central role, providing a powerful tool for establishing the existence and uniqueness of fixed points of contractive mappings in complete metric spaces. Since its introduction, numerous researchers have devoted considerable effort to extending this principle by weakening the contractive conditions or generalizing the underlying metric structure.

One important direction in this development concerns the generalization of metric spaces. In this regard, Hitzler and Seda [1] introduced the concept of dislocated metric spaces, in which the self-distance of a point is not necessarily zero. Unlike classical metric spaces, this generalized structure allows a point to have a nonzero distance from itself while retaining the other essential properties of a metric. This framework provides a broader setting for investigating fixed point problems and has also found applications in logic programming semantics.

Following this fundamental contribution, several researchers investigated fixed point results in dislocated metric spaces and their various extensions. In particular, Zeyada, Hassan, and Ahmed [2] established a generalization of a fixed point theorem due to Hitzler and Seda in the setting of dislocated quasi-metric spaces. Their contribution further demonstrated the applicability of generalized distance structures to fixed point theory and stimulated subsequent investigations involving different contractive conditions and generalized notions of completeness.

Another significant development in the generalization of metric spaces was introduced by Branciari [3] in 2000. He proposed the concept of generalized metric spaces, commonly known as rectangular metric spaces, in which the classical triangle inequality is replaced by a rectangular inequality involving four distinct points. This approach opened a different direction in the study of generalized distance structures and provided new possibilities for extending classical fixed point theorems beyond the framework of ordinary metric spaces.

More recently, Kostić [4] introduced the notion of generalized Branciari metric spaces by incorporating additional distance terms into the classical rectangular inequality. He investigated fundamental properties of these spaces and established modified versions of the Banach and Kannan fixed point theorems. This contribution opened a new direction in the study of generalized metric structures and provided further opportunities for extending classical fixed point results.

Subsequently, Rathee, Asim, and Malhotra [5] investigated generalized Branciari b-metric spaces by incorporating a multiplicative parameter into the generalized Branciari inequality. They established several fixed point results for Banach-type contractions and Kannan contractive mappings. Furthermore, they illustrated the applicability of their theoretical findings through applications to integral equations.

In another recent contribution, Ettayb [6] introduced the concept of dislocated generalized Branciari metric spaces, combining the fundamental ideas of dislocated metric spaces with the generalized Branciari structure. In particular, the author established the Banach fixed point theorem in complete dislocated generalized Branciari metric spaces. Furthermore, the concept of dislocated quasi-generalized Branciari metric spaces was introduced, and a corresponding Banach fixed point theorem was established. These developments provide additional perspectives on the interaction between generalized rectangular inequalities and nonzero self-distances.

The purpose of the present paper is to establish some new fixed point theorems for mappings defined on complete dislocated generalized Branciari b-metric spaces, complete dislocated quasi-generalized Branciari b-metric spaces and complete quasi-generalized Branciari b-metric spaces.

## 2 MAIN RESULTS

We present our main results.

**Definition 1.** Let $X$ be a non-empty set and let $d: X \times X \to \mathbb{R}_+$ be a mapping such that

(i) If $d(x, y) = 0$, then $x = y$;

(ii) For all $x, y \in X$, $d(x, y) = d(y, x)$;

(iii) There exists a real number $s \geq 1$ such that for all $x, y \in X$, and all distinct points $u, v \in X \setminus \{x, y\}$,

$$d(x, y) \leq s(d(x, u) + d(u, v) + d(v, y) + d(x, v) + d(y, u)).$$

Then $d$ is called a dislocated generalized Branciari b-metric (d.g.B.b.m. for short) on $X$, and $(X, d)$ is called a dislocated generalized Branciari b-metric space (d.g.B.b.m.s. in short).

**Definition 2.** Let $X$ be a dislocated generalized Branciari b-metric space. A sequence $\{x_n\}$ in $X$ is said to be a Cauchy sequence if

$$\lim_{n,m \to \infty} d(x_n, x_m) = 0.$$

**Definition 3.** Let $X$ be a dislocated generalized Branciari b-metric space. A sequence $\{x_n\}$ in $X$ converges in $X$ if there exists an element $x \in X$ such that

$$\lim_{n \to \infty} d(x_n, x) = 0.$$

If $\{x_n\}$ converges to $x$, we write $x_n \to x$ as $n \to \infty$. A dislocated generalized Branciari b-metric space in which every Cauchy sequence converges will be called complete.

Now, we introduce the dislocated quasi-generalized Branciari b-metric space as follows:

**Definition 4.** Let $X$ be a non-empty set and let $d: X \times X \to \mathbb{R}_+$ be a mapping such that

(i) If $d(x, y) = d(y, x) = 0$, then $x = y$;

(ii) There exists a real number $s \geq 1$ such that for all $x, y \in X$, and all distinct points $u, v \in X \setminus \{x, y\}$,

$$d(x, y) \leq s(d(x, u) + d(u, v) + d(v, y) + d(x, v) + d(y, u)).$$

Then $d$ is called a dislocated quasi-generalized Branciari b-metric (dq.g.B.b.m. for short) on $X$, and $(X, d)$ is called a dislocated quasi-generalized Branciari b-metric space (dq.g.B.b.m.s. in short).

**Definition 5.** Let $X$ be a dislocated quasi-generalized Branciari b-metric space. A sequence $\{x_n\}$ in $X$ is said to be a Cauchy sequence if

$$\lim_{m,n \to \infty} d(x_n, x_m) = \lim_{m,n \to \infty} d(x_m, x_n) = 0.$$

**Definition 6.** Let $X$ be a dislocated quasi-generalized Branciari b-metric space. A sequence $\{x_n\}$ in $X$ converges in $X$ if there exists an element $x \in X$ such that

$$\lim_{n \to \infty} d(x_n, x) = \lim_{n \to \infty} d(x, x_n) = 0.$$

If $\{x_n\}$ converges to $x$, we write $x_n \to x$ as $n \to \infty$. A dislocated quasi-generalized Branciari b-metric space in which every Cauchy sequence converges will be called complete.

Now, we introduce the quasi-generalized Branciari b-metric space as follows:

**Definition 7.** Let $X$ be a non-empty set and let $d: X \times X \to \mathbb{R}_+$ be a mapping such that

(i) $d(x, y) = d(y, x) = 0$ if and only if $x = y$;

(ii) There exists a real number $s \geq 1$ such that for all $x, y \in X$, and all distinct points $u, v \in X \setminus \{x, y\}$,

$$d(x, y) \leq s(d(x, u) + d(u, v) + d(v, y) + d(x, v) + d(y, u)).$$

Then $d$ is called a quasi-generalized Branciari b-metric (q.g.B.b.m. for short) on $X$, and $(X, d)$ is called a quasi-generalized Branciari b-metric space (q.g.B.b.m.s. in short).

**Definition 8.** Let $X$ be a quasi-generalized Branciari b-metric space. A sequence $\{x_n\}$ in $X$ is said to be a Cauchy sequence if

$$\lim_{m,n \to \infty} d(x_n, x_m) = \lim_{m,n \to \infty} d(x_m, x_n) = 0.$$

**Definition 9.** Let $X$ be a quasi-generalized Branciari b-metric space. A sequence $\{x_n\}$ in $X$ converges in $X$ if there exists an element $x \in X$ such that

$$\lim_{n \to \infty} d(x_n, x) = \lim_{n \to \infty} d(x, x_n) = 0.$$

If $\{x_n\}$ converges to $x$, we write $x_n \to x$ as $n \to \infty$. A quasi-generalized Branciari b-metric space in which every Cauchy sequence converges will be called complete.

**Lemma 1.** Let $X$ be a dislocated generalized Branciari b-metric space and let $\{x_n\}$ be a convergent sequence in $X$. If the sequence $\{x_n\}$ is Cauchy, and $x_n \neq x_m$ for all $n, m \in \mathbb{N}$ with $m \neq n$, then the limit of $\{x_n\}$ is unique.

**Proof.** Suppose that $\{x_n\} \subseteq X$ is a sequence satisfying the conditions of Lemma 1, and suppose that

$$\lim_{n \to +\infty} d(x_n, x) = \lim_{n \to +\infty} d(x_n, y) = 0$$

for some $x, y \in X$. Because $x_n \neq x_m$ for all $n, m \in \mathbb{N}$ with $m \neq n$, there exists $p \in \mathbb{N}$ such that

$$x_n \in X \setminus \{x, y\} \quad \text{for all } n \geq p.$$

Then for $m > n \geq p$ we have:

$$\begin{aligned} d(x, y) \leq s(&d(x, x_n) + d(x_n, x_m) + d(x_m, y) \\ &+ d(x, x_m) + d(x_n, y)) \to 0 \end{aligned}$$

as $n, m \to +\infty$. But this implies $d(x, y) = 0$, and hence $x = y$.

We introduce the next definition.

**Definition 10.** Let $X$ be a dislocated generalized Branciari b-metric space. A self-mapping $S : X \to X$ is called a contraction if there exists $\lambda \in [0, 1)$ such that for each $x, y \in X$,

$$d(Sx, Sy) \leq \lambda d(x, y). \tag{1}$$

In this section, we prove the Banach fixed point theorem in dislocated generalized Branciari b-metric spaces.

**Theorem 11.** Let $X$ be a complete dislocated generalized Branciari b-metric space and let $S$ be a contraction on $X$. Then $S$ has a unique fixed point.

**Proof.** Let $x \in X$ be an arbitrary point and define $x_n = S^n x$ for every $n \in \mathbb{N}_0$. By repeated use of condition (1), we obtain

$$d(x_n, x_{n+1}) \leq \lambda\, d(x_{n-1}, x_n) \leq \cdots \leq \lambda^n\, d(x_0, x_1), \quad n \in \mathbb{N}_0.$$

Hence, $\lim_{n \to \infty} d(x_n, x_{n+1}) = 0$.

If $x_n = x_{n+1}$ for some $n \in \mathbb{N}_0$, then $x_n = Sx_n$, so $x_n$ is a fixed point of $S$. Therefore, assume that $x_n \neq x_{n+1}$ for every $n \in \mathbb{N}_0$.

We next show that the points of the sequence are pairwise distinct. Suppose that $x_n = x_m$ for some $m > n$. Then

$$0 < d(x_n, x_{n+1}) = d(x_m, x_{m+1}).$$

Using (1), we get

$$0 < d(x_m, x_{m+1}) \leq \lambda\, d(x_{m-1}, x_m) \leq \cdots \leq \lambda^{m-n}\, d(x_n, x_{n+1}) < d(x_n, x_{n+1}),$$

which is a contradiction. Thus, the points $x_n$ are pairwise distinct.

We now prove by induction that

$$d(x_0, x_n) \leq s\, b \sum_{k=0}^{n-1} F_{k+1} \lambda^k, \text{ for every } n \in \mathbb{N}, \tag{2}$$

where $b = d(x_0, x_1) + d(x_1, x_2) + d(x_0, x_2)$, $s \geq 1$, and $\{F_k\}$ is the Fibonacci sequence defined by $F_1 = F_2 = 1$ and $F_n = F_{n-1} + F_{n-2}$ for $n \geq 3$. For $n = 1$ and $n = 2$, (2) holds trivially.

Let $n \geq 3$ and suppose that (2) holds for $n - 1$ and $n - 2$. By the generalized Branciari b-metric inequality,

$$d(x_0, x_n) \leq s[d(x_0,x_1) + d(x_1,x_2) + d(x_2,x_n) + d(x_0,x_2) + d(x_1,x_n)]$$

$$\leq s[b + \lambda^2 d(x_0,x_{n-2}) + \lambda\, d(x_0,x_{n-1})]$$

$$\leq s[b + b\lambda^2 \sum_{k=0}^{n-3} F_{k+1}\lambda^k + b\lambda \sum_{k=0}^{n-2} F_{k+1}\lambda^k]$$

$$= sb \sum_{k=0}^{n-1} F_{k+1}\lambda^k,$$

which proves (2).

We also use the Fibonacci-series identity

$$\sum_{k=0}^{\infty} F_{k+1} \lambda^k = 1 / (1 - \lambda - \lambda^2), \text{ for } |\lambda| < (\sqrt{5} - 1)/2.$$

We show that $\{x_n\}$ is a Cauchy sequence. There are two cases.

Case 1. $\lambda \in [0, (\sqrt{5} - 1)/2)$. For $m > n$, conditions (1), (2), and the preceding series identity give

$$d(x_n, x_m) \leq \lambda^n d(x_0, x_{m-n})$$

$$\leq b\lambda^n \sum_{k=0}^{m-n-1} F_{k+1}\lambda^k$$

$$\leq b\lambda^n \sum_{k=0}^{\infty} F_{k+1}\lambda^k = b\lambda^n/(1 - \lambda - \lambda^2) \to 0.$$

Case 2. $\lambda \in [(\sqrt{5} - 1)/2, 1)$. Choose $n_0 \in \mathbb{N}$ sufficiently large so that $\lambda^{n_0} < (\sqrt{5} - 1)/2$. Then

$$d(S^{n_0}u, S^{n_0}v) \leq \lambda^{n_0} d(x, y), \text{ for all } x, y \in X.$$

Applying the same argument to $S^{n_0}$ reduces this case to Case 1. Since $(X, d)$ is complete, there exists $w \in X$ such that

$$\lim_{n \to \infty} d(x_n, w) = 0.$$

By Lemma 1, the limit is unique; hence $\{x_n\}$ is a Cauchy sequence of pairwise distinct points. Finally,

$$d(x_{n+1}, Sw) \leq \lambda\, d(x_n, w) \to 0 \text{ as } n \to \infty \quad (3).$$

It follows that $Sw = w$. Thus $w$ is a fixed point of $S$. Uniqueness follows by a contradiction argument using the contractive condition (1). □

We generalize Definition 10.

**Definition 12.** Let $X$ be a dislocated quasi-generalized Branciari b-metric space. A continuous self-mapping $S : X \to X$ is called a contraction if there exists $\lambda \in [0, 1)$ such that for each $x,y \in X$,

$$d(Sx, Sy) \leq \lambda d(x, y). \tag{4}$$

We have the following theorem which generalizes Theorem 11.

**Theorem 13.** Let $X$ be a complete dislocated quasi-generalized Branciari b-metric space and let $S$ be a contraction on $X$. Then $S$ has a unique fixed point.

**Proof.** The proof is similar to the proof of Theorem 11. □

We obtain the following definition.

**Definition 14.** Let $X$ be a quasi-generalized Branciari b-metric space. A continuous self-mapping $S : X \to X$ is called a contraction if there exists $\lambda \in [0, 1)$ such that for each $x,y \in X$,

$$d(Sx, Sy) \leq \lambda d(x, y). \tag{5}$$

**Theorem 15.** Let $X$ be a complete quasi-generalized Branciari b-metric space and let $S$ be a contraction on $X$. Then $S$ has a unique fixed point.

**Proof.** The proof is similar to the proof of Theorem 11. □

Now, we prove that a Kannan mapping has a unique fixed point in a complete dislocated generalized Branciari b-metric space.

**Theorem 16.** Let $X$ be a complete dislocated generalized Branciari b-metric space. Suppose that $S : X \to X$ is a self-mapping satisfying the following condition:

$$d(Sx, Sy) \leq \lambda[d(x, Sx) + d(y, Sy)], \text{ for all } x, y \in X, \tag{6}$$

where $\lambda \in [0, 1/2)$. Then $S$ has a unique fixed point $w \in X$, such that $\lim_{n \to \infty} d(S^n x, w) = 0$ for every $x \in X$.

**Proof.**
Let $x \in X$ be arbitrary and define $x_n = S^n x$ for every $n \in \mathbb{N}_0$. Repeated use of condition (6) gives

$$d(x_n, x_{n+1}) \leq \lambda[d(x_{n-1}, x_n) + d(x_n, x_{n+1})].$$

Consequently,

$$d(x_n, x_{n+1}) \leq [\lambda/(1 - \lambda)]\, d(x_{n-1}, x_n).$$

Since $\lambda \in [0, 1/2)$, we have $\lambda/(1 - \lambda) \in [0, 1)$. Therefore, the same method used in the proof of Theorem 11 shows that $\{x_n\}$ is a Cauchy sequence in $X$.

Moreover, $S^n$ satisfies the same Kannan-type condition with contractive constant $[\lambda/(1 - \lambda)]^{n-1} \lambda$ for every $n \in \mathbb{N}$. As in Theorem 11, one considers the two cases in which this constant is below or above the threshold $(\sqrt{5} - 1)/2$.

Since $(X, d)$ is complete, there exists $w \in X$ such that $\{x_n\}$ converges uniquely to $w$. Using condition (6) and the generalized Branciari b-metric inequality, we obtain

$$\begin{aligned}
d(w, Sw) &\leq s[d(w, x_n) + d(x_n, x_{n+1}) + d(x_{n+1}, Sw) \\
&\quad + d(w, x_{n+1}) + d(x_n, Sw)] \\
&\leq s[d(w, x_n) + d(x_n, x_{n+1}) + \lambda d(x_n, x_{n+1}) \\
&\quad + d(w, Sw) + d(w, x_{n+1}) + \lambda d(x_{n-1}, x_n) + d(w, Sw)].
\end{aligned}$$

Rearranging the terms gives

$$\begin{aligned}
d(w, Sw) &\leq s/(1 - 2\lambda)\, [d(w, x_n) + (1 + \lambda) d(x_n, x_{n+1}) \\
&\quad + d(w, x_{n+1}) + \lambda d(x_{n-1}, x_n)].
\end{aligned}$$

The right-hand side tends to 0 as $n \to \infty$. Hence $d(w, Sw) = 0$, which implies $Sw = w$. Uniqueness of the fixed point follows from (6). □

We have the following theorem which generalizes Theorem 16.

**Theorem 17.** Let $X$ be a complete dislocated quasi-generalized Branciari b-metric space. Suppose that $S : X \to X$ is a continuous self-mapping satisfying the following condition:

$$d(Sx, Sy) \leq \lambda[d(x, Sx) + d(y, Sy)], \text{ for all } x, y \in X, \tag{7}$$

where $\lambda \in [0, 1/2)$. Then $S$ has a unique fixed point $w \in X$, such that $\lim_{n \to \infty} d(S^n x, w) = 0$ for every $x \in X$.

**Proof.** The proof is similar to the proof of Theorem 16. □

We obtain the following theorem.

**Theorem 18.** Let $X$ be a complete quasi-generalized Branciari b-metric space. Suppose that $S : X \to X$ is a continuous self-mapping satisfying the following condition:

$$d(Sx, Sy) \leq \lambda[d(x, Sx) + d(y, Sy)], \text{ for all } x, y \in X, \tag{8}$$

where $\lambda \in [0, 1/2)$. Then $S$ has a unique fixed point $w \in X$, such that $\lim_{n \to \infty} d(S^n x, w) = 0$ for every $x \in X$.

**Proof.** The proof is similar to the proof of Theorem 16. □

When $s=1$, we finish with the following corollaries.

**Corollary 19.** Let $X$ be a complete dislocated generalized Branciari metric space. Suppose that $S : X \to X$ is a self-mapping satisfying the following condition:

$$d(Sx, Sy) \leq \lambda[d(x, Sx) + d(y, Sy)], \text{ for all } x, y \in X, \tag{9}$$

where $\lambda \in [0, 1/2)$. Then $S$ has a unique fixed point $w \in X$, such that $\lim_{n \to \infty} d(S^n x, w) = 0$ for every $x \in X$.

**Corollary 20.** Let $X$ be a complete dislocated quasi-generalized Branciari metric space. Suppose that $S : X \to X$ is a continuous self-mapping satisfying the following condition:

$$d(Sx, Sy) \leq \lambda[d(x, Sx) + d(y, Sy)], \text{ for all } x, y \in X, \tag{10}$$

where $\lambda \in [0, 1/2)$. Then $S$ has a unique fixed point $w \in X$, such that $\lim_{n \to \infty} d(S^n x, w) = 0$ for every $x \in X$.

**Corollary 21.** Let $X$ be a complete quasi-generalized Branciari metric space. Suppose that $S : X \to X$ is a continuous self-mapping satisfying the following condition:

$$d(Sx, Sy) \leq \lambda[d(x, Sx) + d(y, Sy)], \text{ for all } x, y \in X, \tag{11}$$

where $\lambda \in [0, 1/2)$. Then $S$ has a unique fixed point $w \in X$, such that $\lim_{n \to \infty} d(S^n x, w) = 0$ for every $x \in X$.

## 3 CONCLUSIONS

In this paper, we introduce the notions of dislocated generalized Branciari b-metric spaces, dislocated quasi-generalized Branciari b-metric spaces and quasi-generalized Branciari b-metric spaces. We establish the Banach and Kannan fixed point theorems in complete dislocated generalized Branciari b-metric spaces. The proof is based on an iterative approach and a two-step induction argument involving the Fibonacci sequence. Furthermore, we extend the obtained results to complete dislocated quasi-generalized Branciari b-metric spaces and complete quasi-generalized Branciari b-metric spaces under an appropriate continuity assumption. These results contribute to the development of fixed point theory in generalized metric structures.